# A Linear Reparameterization of PROMETHEE I and II methods, with Applications to Achievable Flow Scores and Robust Ordinal Regression

Alexandre Flachs [a,*] and Yves De Smet [a]

[a] *Université libre de Bruxelles, Ecole polytechnique de Bruxelles, Computer and Decision Engineering department - SMG research unit, Brussels, Belgium*

## Abstract

PROMETHEE I and II are widely used Multiple Criteria Decision Aiding (MCDA) outranking methods. They allow a decision maker to build a partial and a complete ranking of a finite set of alternatives based on provided preference parameters. In this paper, we propose a reformulation of traditional preference parameters, provided that the performance table is known and fixed. This formulation is equivalent to traditional one in terms of ranking possibilities, but it provides novel perspectives on these methods. First, we characterize the set of flow scores that can be obtained by varying the set of parameters. This characterization highlights the well-known role of the set of alternatives in constructing rankings with PROMETHEE methods and reveals additional structural properties. Second, this parameterization is used to reformulate approaches of Robust Ordinal Regression (ROR) for PROMETHEE as more compact linear and mixed integer optimization problems. The proposed models require no more variables and substantially fewer structural constraints than the existing PROMETHEE-GKS formulations. Computational experiments confirm the validity of the new parameterization and that the reformulation of ROR substantially reduces computation time (especially for performance tables with repeated evaluations). Overall, the proposed approach provides both geometric insight into achievable rankings and a compact optimization framework.

[*] Corresponding author. E-mail address: alexandre.flachs@ulb.be

---

# 1. Introduction

Most real-life decision problems involve multiple conflicting criteria. Though they are often simplified into problems composed of a unique criterion - often of economical nature -, practitioners rapidly noticed that such approaches are not expressive enough to consider the subtleties of their problems. Multiple Criteria Decision Aid (MCDA) methods were proposed during the second half of the twentieth century to tackle this issue (Greco et al., 2016). Among them, outranking methods rely on pairwise comparisons between all alternatives to provide insight to decision makers (DMs) regarding their problem. PROMETHEE methods are a family of outranking methods introduced in 1982 by Brans & De Smet (2016) with the PROMETHEE I and II methods, which allow DMs to construct a partial and a complete ranking of a finite set of alternatives. These are described in the next section. In addition, they have been extensively used in practical applications as attested by a comprehensive review dating from 2010 (Behzadian et al., 2010), which collected published applications of PROMETHEE methods in fields such as health care, finance, logistics and transportation, etc.

When using PROMETHEE I or II, a DM is required to provide preference parameters used to compute outranking flow scores associated with each alternative to derive a partial or a complete ranking. These scores are easy to compute once the parameters are fixed. Nevertheless, their range of possible values and thus the range of possible rankings is less transparent when parameters are allowed to vary. This is mainly due to two facts. First, two types of parameters interact to compute the scores (weights and preference functions (PFs), see below). Second and mostly, the scores are computed by comparing every alternative against every other. This point in particular makes it very difficult to predict how a change in parameters can affect the scores, hence the ranking.

The remainder of this paper is structured as follows. PROMETHEE methods and related work are introduced in section 2. The main contribution of this work is then presented in section 3. It consists of a novel linear parameterization of PROMETHEE scores for fixed performance tables. This parameterization is then used in various contexts to display its usefulness and versatility. First, we provide geometric insights regarding the outranking flow scores, in particular on the achievable scores (hence rankings) in section 4 and characterize the set of achievable flow scores. Second, we reformulate aggregation-disaggregation approaches for PROMETHEE methods, in particular the formulation of Robust Ordinal Regression (ROR) proposed by PROMETHEE-GKS by Kadziński et al. (2012), as intuitive and compact Linear Optimization Problems (LOPs) in section 5. The gain in problem size leads to important computational speedups, as shown in section 6.

## 2. Background and related work

### *2.1. The PROMETHEE I and II Methods*

This section contains a brief technical introduction to the PROMETHEE I and II methods. We refer the interested reader to (Brans & De Smet, 2016) for more details. Let $A = \{a_1, \dots, a_n\}$ be a set of $n$ alternatives evaluated on the $q$ criteria $K = \{1, \ldots, q\}$, each associated with a performance function $g_k : A \to \mathbb{R}$ such that alternatives with high evaluations are preferred (without any loss of generality). The combination of $A$ and $\{g_k, k \in K\}$ is called the performance table. Orders are represented using the $\succsim$ notation with symmetric part $\sim$ ($a \sim b$ if $a \succsim b$ and $b \succsim a$) and asymmetric part $\succ$ ($a \succ b$ if $a \succsim b$ and not $b \succsim a$). The PROMETHEE I (resp. II) method can be used to build a partial (resp. complete) order on $A$ by associating outranking flow scores to each alternative and comparing these. For each criterion $k \in K$, let $\mathscr{D}_k = \{d_k(a, b) = g_k(a) - g_k(b) : a, b \in A\}$. A *unicriterion preference index* is computed for all criteria and every pair of alternatives as $\pi_k(a, b) = P_k\big(d_k(a, b)\big)$ where $P_k : \mathscr{D}_k \to [0, 1]$ is called the preference function (PF) associated with criterion $k$. It is a preference parameter defined by the DM that should be non-decreasing (*monotony*) and satisfy $P_k(0) = 0$ (*no self-preference*) to be coherent with $g_k$. Unicriterion preference indices are then aggregated into global preference indices as a weighted sum with normalized nonnegative weights $\omega_k, k \in K$: $\pi(a, b) = \sum_{k \in K} \omega_k \cdot \pi_k(a, b)$. Finally, the positive, negative, and net flow scores of each alternative are defined as :

$$\phi^+(a) = \frac{1}{n-1} \sum_{b \in A} \pi(a, b) \tag{1a}$$

$$\phi^-(a) = \frac{1}{n-1} \sum_{b \in A} \pi(b, a) \tag{1b}$$

$$\phi(a) = \phi^+(a) - \phi^-(a) \tag{1c}$$

The partial order $\succsim^{\mathrm{I}}$ given by PROMETHEE I is

$$\begin{cases} a \succ^{\mathrm{I}} b \text{ if } \ \phi^+(a) > \phi^+(b) \wedge \phi^-(a) \leq \phi^-(b) \\ \qquad\quad \text{ or } \ \phi^+(a) \geq \phi^+(b) \wedge \phi^-(a) < \phi^-(b) \\ a \sim^{\mathrm{I}} b \text{ if } \ \phi^+(a) = \phi^+(b) \wedge \phi^-(a) = \phi^-(b) \end{cases} \tag{2}$$

If none of $a \succ^{\mathrm{I}} b$, $b \succ^{\mathrm{I}} a$ and $a \sim^{\mathrm{I}} b$ is verified, $a$ is said incomparable to $b$. The complete order $\succsim^{\mathrm{II}}$ given by PROMETHEE II is

$$
\begin{cases} a \succ^{\mathrm{II}} b \text{ if } \phi(a) > \phi(b) \\ a \sim^{\mathrm{II}} b \text{ if } \phi(a) = \phi(b) \end{cases} \tag{3}
$$

Let us note that in practice, one often defines the PFs by restricting the possibilities to a family of PFs (or a *shape* of PF) in which each element is defined by a restricted set of real parameters. For example, a *U-shape* PF of parameter $q$ is defined as zero if its argument is smaller than $q$ and one otherwise. When the shape of a PF is specified, its domain is implicitly extended from $P_k : \mathscr{D}_k \to [0, 1]$ to $P_k : \mathbb{R} \to [0, 1]$. We do not make any hypothesis regarding the shape of any PF in this work, but following the traditional terminology we define the indifference and preference) thresholds $q_k$ and $p_k$ as $q_k = \max\{d \in \mathscr{D}_k : P_k(d) = 0\}$ and $p_k = \min\{d \in \mathscr{D}_k : P_k(d) = 1\}$. If the sets are empty, we define $q_k = 0$ and $p_k = \max \mathscr{D}_k + 1$.

Considering the imprecise nature of parameters values, it is important to analyse the robustness of obtained results. Much work has been conducted on the subject. Perturbation-based sensitivity analysis takes places at the end of the decision process and consists of computing how much some parameters can change without influencing some part of the ranking. Regarding PROMETHEE methods, see (Doan & De Smet, 2018; Flachs & De Smet, 2025; Liu & Liu, 2024; Mareschal, 1988; Wolters & Mareschal, 1995). Other approaches do not start from given values of parameters and focus on conclusions drawn from the performance table and imprecise information provided by the DM. These are usually meta-frameworks such as Stochastic Multicriteria Acceptability Analysis (SMAA, (Lahdelma et al., 1998)) adapted to PROMETHEE by Corrente et al.

(2014), or Robust Ordinal Regression (ROR, (Greco et al., 2010)), adapted to PROMETHEE by Kadziński et al. (2012). We present the latter in more details in the next section.

### *2.2. Robust Ordinal Regression for PROMETHEE*

As proposed for aggregation-disaggregation procedures (Jacquet-Lagrèze & Siskos, 2001), let us suppose that the DM is able to provide holistic reference information on their problem. We restrict ourselves to the case where this information is a reference partial ranking of alternatives denoted by $\succsim_R$. Given a MCDA method, we say that an *instance* of its parameters is compatible with $\succsim_R$ if the ranking obtained by applying the method with this instance is compatible with $\succsim_R$. As several instances of parameters might be compatible with $\succsim_R$, one can either choose a method to select a particular instance (*e.g.* as in UTASTAR (Siskos et al., 2016)) or perform ROR to draw robust conclusions based on all valid instances of parameters. Of course, for a given method and $\succsim_R$ there might not be any compatible instance of parameters. In this case, the DM should either change some reference information, or use a model that does not fully agree with their preferences.

The main idea behind ROR is the construction of two binary relations inferred from $\succsim_R$:

- A necessary relation $\succsim^N$ such that $a \succsim^N b$ if and only if $a \succsim b$ in all instances of parameters compatible with $\succsim_R$.
- A possible relation $\succsim^P$ such that $a \succsim^P b$ if and only if $a \succsim b$ in at least one instance of parameters compatible with $\succsim_R$.

Kadziński et al. (2012) and Greco et al. (2010) propose to complement the information provided by $\succsim^N$ and $\succsim^P$ by computing the best and worst possible ranks of each alternative. Relying on these robust pieces of information, the DM can deepen their understanding of the problem they face and later refine preference information if needed. The concepts of ROR have been adapted to the PROMETHEE I and II methods in (Kadziński et al., 2012). The authors propose several LOPs and Mixed-Integer optimization problems MIOPs in order to transform the reference set of comparisons into conclusions in the form of: necessary and possible relations between alternatives, extreme ranks of alternatives, and extreme outranking flow scores of alternatives. The linear variables introduced in these problems are the weighted pairwise per-criterion preference indices $\xi_k(a, b) := \omega_k \cdot \pi_k(a, b)$ for $k \in K$ and $(a, b) \in A^2$ and technical variables. This implies that the number of variables in these problems is at least $q \cdot C_n^2$, where $C_n^k = \frac{n!}{k!(n-k)!}$ is the $(k, n)$-th binomial coefficient. The number of variables thus scales as $O\left(qn^2\right)$ Moreover, since $\pi_k(a, b) := P_k\left(d_k(a, b)\right)$, this choice of problem variables requires the introduction of multiple constraints in order to guarantee the required structure of PFs (monotony and no self-preference). According to Kadziński et al. (2012), this introduces at least $q \cdot C_n^4$ constraints.

### *2.3. Scope and Contributions*

The main contribution of this work is Theorem 3.1.1, presented in section 3. It is a novel parameterization of PROMETHEE flow scores that is then used to :

- provide insights regarding *how* preference parameters influence the ranking,
- characterize the set of net flow scores that can be obtained from a given performance table,
- reformulate ROR for PROMETHEE with far fewer variables, leading to substantial speedups.

This parameterization is tied to the considered performance table. This is not a drawback for many applications such as aggregation–disaggregation procedures, where reference alternatives are fixed during elicitation, but it means that the learned parameters are directly defined on observed performance differences. Some authors even argue that some decision processes can *only* be done after the performance table is fixed and that if it is modified, the models (i.e. parameters) must be reconstructed (see for example (Norese, 2023, sec. 3.3.2)). Nonetheless, generalization to varying sets of alternatives remains interesting and is left for future work. Accordingly, PROMETHEE-GKS was reformulated using the novel parameterization, leading to much more compact LOPs and faster solve times.

## 3. Linear formulation of PROMETHEE’s flow scores

This section contains the main contribution of this work: a novel parameterization of PROMETHEE’s outranking flow scores. A toy example is provided to illustrate how this parameterization compares to standard PROMETHEE formulations. Throughout the remainder of this document, the performance table is assumed to be fixed.

### *3.1. Main result*

Let us first note that since the preference table is fixed, each PF is technically used as a discrete function. For each criterion $k$, let $\mathcal{M}_k = \{d \in \mathcal{D}_k : d \geq 0\}$ and let $T_k = |\mathcal{M}_k| - 1$ be the number of nonzero elements of $\mathcal{M}_k$. Label the elements of $\mathcal{M}_k$ in increasing order $m_{k,0} < \ldots < m_{k,T_k}$. Note that, $T_k \leq C_n^2$. Each PF is uniquely defined from the values it takes on $\mathcal{M}_k$, hence $T = \sum_k T_k$ parameters uniquely define all PFs (at the points required by PROMETHEE). For $t = 1, \ldots, T_k$, let $\Delta\theta_{k,t} = P_k(m_{k,t}) - P_k(m_{k,t-1}) \geq 0$ be the increment of preference associated to an increase of a difference of performances from $m_{k,t-1}$ to $m_{k,t}$. Then the PFs can be expressed as

$$P_k(d) = \sum_{t:m_{k,t} \leq d} \Delta\theta_{k,t}, \tag{4}$$

with the convention that the sum over an empty set is zero, as illustrated in Fig. 1. Let us emphasize again that this is true under the assumption that the performance table is fixed, as is often implicitly considered.

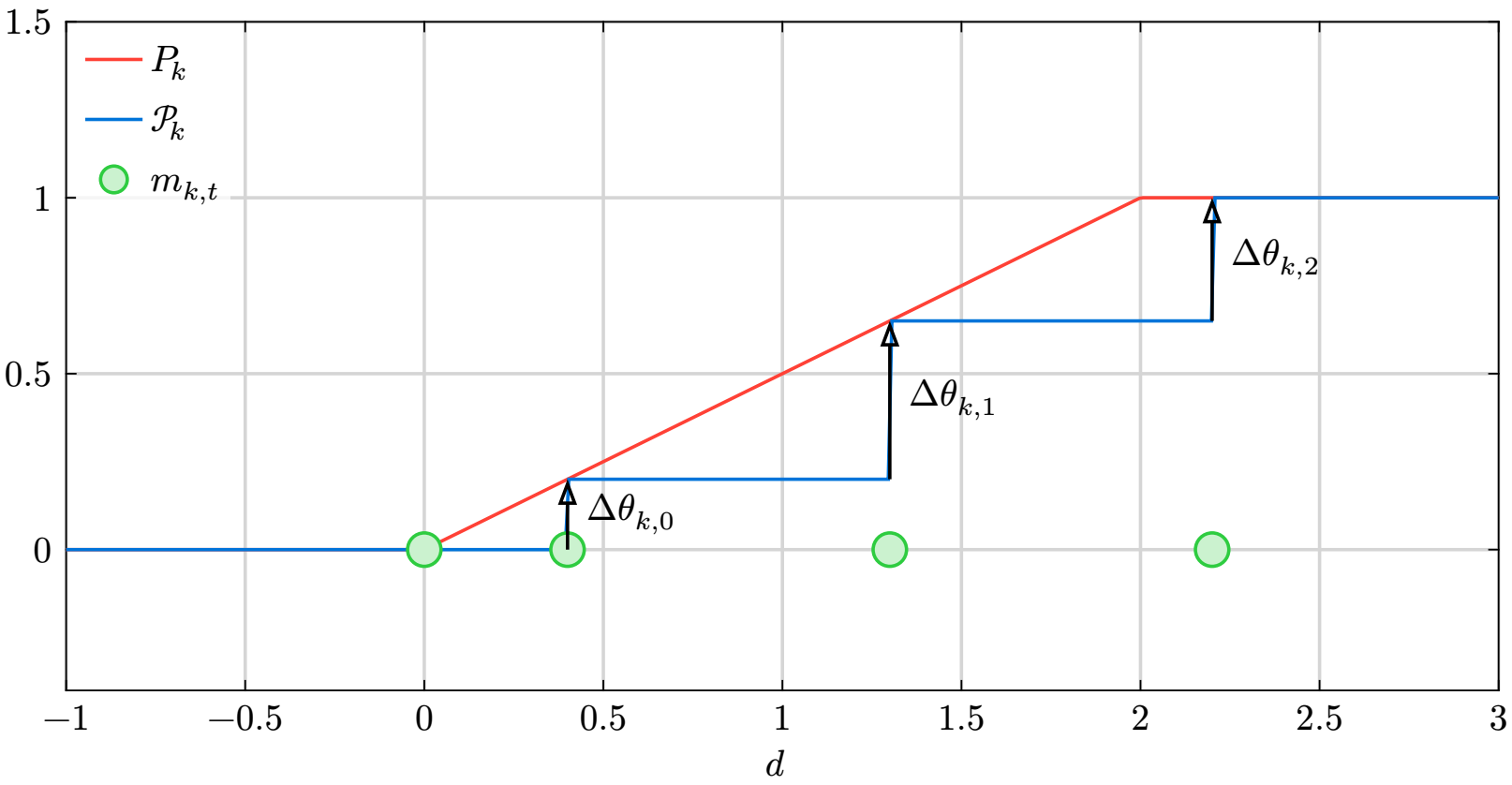

Figure 1: Comparison between the traditionnal representation of a PF of v-shape (red) and the increment-based new formulation (blue). Green dots represent elements of $\mathcal{M}_k$, i.e. the observed nonnegative differences of performances.

We now show how the positive, negative and net flow scores can be computed using the newly introduced parameters instead of traditional PFs. For any alternative $a \in A$ and each $(k, t)$, let $W_{a,k,t}$ (resp. $L_{a,k,t}$) be the number of wins (resp. losses) of $a$ over other alternatives at level $m_{k,t}$:

$$W_{a,k,t} = \#\{b \in A \mid d_k(a, b) \geq m_{k,t}\} \tag{5a}$$

$$L_{a,k,t} = \#\{b \in A \mid d_k(b, a) \geq m_{k,t}\}. \tag{5b}$$

Finally, the balance of wins and losses of level at least $m_{k,t}$ is $s_{a,k,t} = W_{a,k,t} - L_{a,k,t}$. Using these, the outranking flow scores can be computed as presented in the following theorem.

**Theorem 3.1.1.** *Under the assumption that the performance table is fixed, the positive, negative and net flow score of each alternative $a \in A$ can be computed as*

$$\phi^{+}(a) = \frac{1}{n-1} \sum_{k=1}^{q} \sum_{t=1}^{T_k} W_{a,k,t} \beta_{k,t}, \tag{6a}$$

$$\phi^{-}(a) = \frac{1}{n-1} \sum_{k=1}^{q} \sum_{t=1}^{T_k} L_{a,k,t} \beta_{k,t}, \tag{6b}$$

$$\phi(a) = \frac{1}{n-1} \sum_{k=1}^{q} \sum_{t=1}^{T_k} s_{a,k,t} \beta_{k,t} \tag{6c}$$

*where $W_{a,k,t}$, $L_{a,k,t}$, and $s_{a,k,t}$ depend only on the performances (of all alternatives) and $\beta_{k,t} := \omega_k \Delta\theta_{k,t}$ are preference parameters.*

*Proof.* Define $\beta_{k,t} = \omega_k \Delta\theta_{k,t} \geq 0$, substitute eq. (4) into eq. (1) and exchange the sums to obtain the desired result. $\square$

To lighten the rest of this document, we define $\beta \in \mathbb{R}^T$ as a vector with entries $\beta_{k,t}$. As explained below, $\beta$ must follow some structural conditions similarly to weights and PFs. Let $\mathscr{B} \subset \mathbb{R}^T$ denote the set of valid instances of $\beta$, which will be defined more precisely in section 3.3.

For a fixed performance table, every PROMETHEE model with monotone PFs induces a vector $\beta \in \mathscr{B}$. Conversely, every $\beta \in \mathscr{B}$ induces normalized weights and monotone PFs on the observed difference levels. The new parameterization is denoted the $\beta$-formulation of PROMETHEE methods below. The $\beta$ and the traditional formulations differ by a major aspect. For a given $k \in K$, the values of $\xi_k(a, b) = \omega_k \cdot \pi_k(a, b)$ cannot be defined independently since they are bound to the PF $P_k$, which must be non-decreasing. Those preference parameters are structurally intertwined by constraints of the form $\left[ d_k(a, b) > d_k(c, d) \Rightarrow \xi_k(a, b) \geq \xi_k(c, d) \right]$ for all $a, b, c, d \in A$. In contrast, the $\beta$-formulation naturally enforces that PFs are monotone ($\beta_{k,t} \geq 0$) without structural constraints.

As flow scores are linear in $\beta$, Theorem 3.1.1 enables the use of LO tools to address problems related to PROMETHEE methods. The first main restriction is that this parameterization is heavily tied to the fixed performance table; generalizing it to varying sets of alternatives should be the subject of future work. The second one is that the number of parameters $T$ can scale as $O\left(qn^2\right)$ with the size of the performance table. Scalability issues are evaluated in computational experiments presented in section 6.

### 3.2. Toy example

As an illustrative example, let us consider the problem composed of two criteria $g_1, g_2$ and three alternatives $a, b, c$ of respective performances $(0, 0)$, $(-1, 2)$ and $(1, -1)$ as summarized in Table 1.

The strictly positive magnitudes on the first criterion are $\mathcal{M}_1 = \left\{ m_{1,0} = 0, m_{1,1} = 1, m_{1,2} = 2 \right\}$ and on the second $\mathcal{M}_2 = \left\{ m_{2,0} = 0, m_{2,1} = 1, m_{2,2} = 2, m_{2,3} = 3 \right\}$. Let us consider that the weights associated with the criteria are respectively set to $w_1 = 0.2$ and $w_2 = 0.8$, and that $P_1$ is usual ($d > 0 \Rightarrow P_1(d) = 1$) and $P_2$ is of V-shape with indifference (see (Brans & De Smet, 2016)) with parameters $q = 0.5$, $p = 2$. Then $\Delta\theta_{1,1} = 1$, $\Delta\theta_{1,2} = 0$, and $\Delta\theta_{2,1} = \frac{1}{3}$, $\Delta\theta_{2,2} = \frac{2}{3}$, and $\Delta\theta_{2,3} = 0$. The number of wins, losses and the win-loss balances of these alternatives are summarized in Table 2 alongside the values of $\beta$ corresponding to the given weights and PFs. One can check that $\sum_{k,t} \beta_{k,t} = 1$.

Table 1: Performance table of the toy example.

| Alt. | $a$ | $b$ | $c$ |
|---|---|---|---|
| $g_1$ | 0 | −1 | 1 |
| $g_2$ | 0 | 2 | −1 |

Table 2: Per-criterion wins, losses and win-loss balances of alternatives from the toy-example on both criteria and the $\beta$ parameters corresponding to weights $(0.2, 0.8)$ and PFs respectively usual and V-shape with indifference of parameters $q = 0.5$, $p = 2$.

| Magnitudes | $m_{1,1}$ | $m_{1,2}$ | $m_{2,1}$ | $m_{2,2}$ | $m_{2,3}$ |
| --- | --- | --- | --- | --- | --- |
| $W_a$ | 1 | 0 | 1 | 0 | 0 |
| $W_b$ | 0 | 0 | 2 | 2 | 1 |
| $W_c$ | 2 | 1 | 0 | 0 | 0 |
| $L_a$ | 1 | 0 | 1 | 1 | 0 |
| $L_b$ | 2 | 1 | 0 | 0 | 0 |
| $L_c$ | 0 | 0 | 2 | 1 | 1 |
| $s_a$ | 0 | 0 | 0 | $-1$ | 0 |
| $s_b$ | $-2$ | $-1$ | 2 | 2 | 1 |
| $s_c$ | 2 | 1 | $-2$ | $-1$ | $-1$ |
| $\beta$ | $\frac{2}{10}$ | 0 | $\frac{8}{30}$ | $\frac{16}{30}$ | 0 |

By using Theorem 3.1.1, one can obtain

$$\phi^{+}(a) = \frac{W_a \cdot \beta}{2} = \frac{7}{30}, \tag{7a}$$

$$\phi^{-}(a) = \frac{L_a \cdot \beta}{2} = \frac{1}{2}, \tag{7b}$$

$$\phi(a) = \frac{s_a \cdot \beta}{2} = -\frac{4}{15}, \tag{7c}$$

and similarly $\phi^+(b) = \frac{4}{5}$, $\phi^-(b) = \frac{1}{5}, \phi(b) = \frac{3}{5}$, $\phi^+(c) = \frac{1}{5}, \phi^-(c) = \frac{8}{15}$, and $\phi(c) = -\frac{1}{3}$, which is consistent with the results obtained using eq. (1).

### *3.3. Interpretation of the parameters*

As $\beta_{k,t} = \omega_k \Delta\theta_{k,t}$, these new parameters can be interpreted as a weighted increment of preference when a difference of performance on criterion $k$ shifts from $m_{k,t-1}$ to $m_{k,t}$. This does not seem as intuitive as standard PROMETHEE parameters, but we will show below how those can be deduced from $\beta$. The difficulty of the interpretation is expected. Presenting traditional parameters as dissociated elements gives the impression that they can be interpreted independently, each defined to model distinct parts of the DM preferences. This vision has already been discussed above, we argue that it is misleading. The $\beta$-formulation is thus more difficult to interpret, but leads to less cluttered conclusions.

To that end, let us first suppose that the PF associated with each criterion reaches one, or more formally that for all $k \in K$, $\max_{d \in \mathscr{D}_k} P_k(d) = 1$. This can be done without loss of generality as explained further below. Then, one can deduce the weights and PFs corresponding to a given $\beta \in \mathscr{B}$ by noticing that $\sum_{t=1}^{T_k} \Delta\theta_{k,t} = \max_{d \in \mathscr{D}_k} P_k(d) = 1$ and thus $\sum_{t=1}^{T_k} \beta_{k,t} = \sum_{t=1}^{T_k} \omega_k \Delta\theta_{k,t} = \omega_k$. Then $\Delta\theta_{k,t} = \frac{\beta_{k,t}}{\omega_k}$ by definition. One can also conclude that:

$$\sum_{k,t} \beta_{k,t} = \sum_k \omega_k = 1. \tag{8}$$

Thus, given $\beta$, one can always reconstruct weights and PFs and interpret them as they would interpret traditional PROMETHEE preference parameters. However, as the $\beta$-parameterization is not associated to any shape of PF, there is no guarantee that a general instance of $\beta$ correspond to PFs of a given family.

If for a given instance of PROMETHEE parameters some PF does not reach one as supposed in the previous paragraph, the following lemma guarantees that one can find another instance such that every PF reaches one which preserves the constructed rankings.

**Lemma 3.3.1.** *Let us consider an instance of PROMETHEE parameters* $\{\omega_k, P_k\}_{k=1}^{q}$*, define for each criterion* $\overline{\pi}_k := \max_{d \in \mathscr{D}_k} P_k(d)$ *and suppose that for at least one criterion* $k \in K$*,* $\overline{\pi}_k \in ]0, 1[$*. Imposing the following changes to the parameters defines a new instance* $\{\tilde{\omega}_k, \tilde{P}_k\}_{k=1}^{q}$ *equivalent to the first regarding the PROMETHEE I and II preference relations:*

$$\tilde{\omega}_k = \frac{\omega_k \overline{\pi}_k}{\sum_{k=1}^{q} \omega_k \overline{\pi}_k}, \tag{9a}$$

$$\widetilde{P}_k(d) = \frac{P_k(d)}{\overline{\pi}_k}, \tag{9b}$$

*with* $\max_{d \in \mathscr{D}_k} \widetilde{P}_k(d) = 1$ *and* $\sum_{k=1}^{q} \tilde{\omega}_k = 1$.

The proof is provided in supplementary material.

The condition that $\overline{\pi}_k \neq 0$ is reasonable since $\overline{\pi}_k = 0$ would imply that $P_k$ is the null function, hence the DM considers all alternatives on criterion $k$ indifferent. Since PROMETHEE is subject to the preferential independence assumption, removing a non-discriminating criterion does not change the ranking. According to lemma 3.3.1, we can thus assume without loss of generality that $\overline{\pi}_k = 1$ for all criteria in the rest of this document (otherwise, apply transformation (9)) or similarly that $\sum_{k,t} \beta_{k,t} = 1$.

# 4. Geometry of achievable flow scores

The linearity established in Theorem 3.1.1 makes it possible to study not only one ranking produced by one parameter instance, but the whole set of rankings that can be obtained by varying the parameters. This section contains multiple results towards this interpretation.

## *4.1. Some theoretical results on flow scores*

This section contains theoretical results that are direct corollaries of Theorem 3.1.1.

Let us first note that by construction, each $\beta_{k,t}$ must be nonnegative and according to eq. (8) they sum to one. This means that $\mathscr{B}$, the set of valid instances of $\beta$, is the standard simplex of $\mathbb{R}^T$, denoted by $\Delta_T := \left\{ \beta \in \mathbb{R}^T : \beta_{k,t} \geq 0, \sum_{k,t} \beta_{k,t} = 1 \right\} = \mathscr{B}$. Let us define the vector of net flow scores associated to $A$ as $\vec{\phi}$ such that $\left( \vec{\phi} \right)_i = \phi(a_i)$ and similarly for the vectors of positive and negative flow scores. Given a performance table, we are interested in finding the set of all vectors of outranking flow scores one could obtain by fixing the appropriate $\beta \in \mathscr{B}$. Let $\Phi^+$, $\Phi^-$, and $\Phi$ denote these sets for the vectors of positive, negative and net flow scores. Let us construct for each alternative a row vector $W_a$ of $\mathbb{R}^T$ indexed by two elements $(k, t)$ with components $\left( W_a \right)_{k,t} = W_{a,k,t}$ and stack those into a $n \times T$ matrix $W$. Then by Theorem 3.1.1 one has $\vec{\phi}^+ = \frac{W\beta}{n-1}$. Similarly, one can construct matrices $L$ and $S$ such that $\vec{\phi}^- = \frac{L\beta}{n-1}$ and $\vec{\phi} = \frac{S\beta}{n-1}$. Thus

$$\Phi = \left\{ \frac{S\beta}{n-1} : \beta \in \mathscr{B} \right\} = \frac{S}{n-1} \mathscr{B}. \tag{10}$$

As any linear transformation of a simplex is a convex polytope (Ziegler, 1995), one can immediately conclude that $\Phi$ is a convex polytope. Furthermore, since $\mathscr{B}$ is the standard simplex, this polytope can even be characterized.

**Proposition 4.1.1 (Polytope of achievable flow vectors).** *For a fixed performance table and under the normalization hypothesis* $\sum_{k,t} \beta_{k,t} = 1$*, the set of all vectors of net flow scores achievable by varying* $\beta$*,* $\Phi$*, is*

$$\Phi = conv\left\{ \frac{(S)_{k,t}}{n-1} : k \in K, t = 1, \ldots, T_k \right\}. \tag{11}$$

*where* $(S)_{k,t}$ *is the* $(k,t)$*-th column of* $S$*. Similarly, the reachable vectors of positive and negative flow scores* $\Phi^+$ *and* $\Phi^-$ *are the convex hulls of the corresponding columns of* $W/(n-1)$ *and* $L/(n-1)$

Let us note that the reachable polytope is defined only by the table of performances and that the preference parameters defined by the DM are used to select one $\vec{\phi} \in \Phi$.

Since PROMETHEE I and II ranking are determined by the comparisons of outranking flow scores, fixing a (partial) ranking is equivalent to imposing constraints of the form $\phi(a_i) \geq \phi(a_j) \Leftrightarrow (S\beta)_i \geq (S\beta)_j$ or

$$\begin{cases} \phi^+(a_i) \geq \phi^+(a_j) \\ \phi^-(a_i) \leq \phi^-(a_j) \end{cases} \Leftrightarrow \begin{cases} (W\beta)_i \geq (W\beta)_j \\ (L\beta)_i \leq (L\beta)_j \end{cases} \tag{12}$$

which are linear constraints. Thus, the set of $\beta$ that produce one given ranking is a polyhedral region inside the simplex $\mathscr{B}$, whose faces are the hyperplanes $\sum_{k,t} (s_{i,k,t} - s_{j,k,t}) \beta_{k,t} = 0$. Standard tools of LO can thus be used within aggre-gation-disaggregation procedures to learn valid instances of parameters from pairwise reference information. This is the main idea behind section 5.

The normalization of $\beta$ given by eq. (8) and the characterization of Proposition 4.1.1 lead to a second interpretation of these new parameters. One can consider $\beta$ (as a whole) as a normalized distribution of preference importance over both criteria ($k$) and discrimination levels within criteria ($m_{k,t}$). Since the vector of net flow scores can be computed as $\vec{\phi} = \frac{1}{n-1} \sum_{k,t} \beta_{k,t} s_{\cdot,k,t}$, $\beta_{k,t}$ describes the relative importance assigned to the column $s_{\cdot,k,t}$ over other columns.

## *4.2. Pareto efficiency does not imply first rank reachability*

Let us consider again the performance table of the toy example given in Table 1 presented in section 3.2. Determining whether $a$ can be ranked first or not is equivalent to determining whether the following system of linear inequalities admits a solution:

$$\begin{cases} \phi(a) \geq \phi(b) \\ \phi(a) \geq \phi(c) \end{cases} \Leftrightarrow \begin{cases} s_a \cdot \beta \geq s_b \cdot \beta \\ s_a \cdot \beta \geq s_c \cdot \beta \end{cases}. \tag{13}$$

The equivalence follows from Theorem 3.1.1. According to Table 2, $s_a = (0, 0, 0, -1, 0)$. Since $\beta_{k,t} \geq 0$ for any $k, t$ one can immediately conclude that $\phi(a) = s_a \cdot \beta \leq 0$. As $\sum_{\alpha \in A} \phi(\alpha) = 0$ (by centrality) there only are two possible situations: $\phi(a) = 0$ and system (13) is only valid if $\phi(a) = \phi(b) = \phi(c) = 0$ (all alternatives tie) ; or $\phi(a) < 0$ and either $\phi(c) > 0$ or $\phi(b) > 0$ by centrality. Thus System (13) cannot be verified. By generalizing the above argument, one easily obtains the following certificate of non-reachability of the first rank based on the performance table.

**Proposition 4.2.1.** *For a fixed performance table and given alternative* $a$*, if all entries of* $s_a$ *are nonpositive, then* $a$ *cannot be ranked first (without ties) by using the PROMETHEE II method, for any instance of parameters.*

One can easily verify that $a$ is Pareto efficient in the above example.

**Proposition 4.2.2.** *There exist performance tables such that at least one alternative is Pareto efficient but cannot be ranked first (without ties) by using the PROMETHEE II method, for any instance of parameters.*

From a structural perspective, this result should not be surprising. Pareto-efficiency is a property based only on direct pairwise comparisons between alternatives (“Is an alternative dominated by another one?”). In contrast, PROMETHEE methods axiomatically rely on comparison between all alternatives (see (Dejaegere et al., 2022) for more details). Even if an alternative is “good” in comparison to the others independently, it might not be “good enough” overall. However, it is well known that alternatives that can be first are always non-dominated (Brans & De Smet, 2016).

In addition, the fact that some Pareto efficient alternatives cannot be ranked first is not specific to PROMETHEE II. For example when considering the weighted sum methods, a classical result from convex optimization is that only alternatives lying on the upper convex hull of $A$ (in the space of performances) can be ranked first. This raises questions regarding the alternatives that actually can be first when using PROMETHEE II and regarding the structure of the ranking that can immediately be deduced by the $S$ matrix associated to a performance table. These are left for future work.

# 5. Reformulation of ROR procedures

This section contains an aggregation-disaggregation procedure for PROMETHEE methods heavily inspired by ROR and PROMETHEE-GKS in particular.

## *5.1. Compatibility of a reference ranking*

Let us suppose that, a DM provides a reference partial ranking of $A$ denoted by $\succsim_R$ and composed of $\eta_R$ pairwise comparisons to represent their holistic judgment. A natural question raised by many (*e.g.* (Greco et al., 2024; Kadziński et al., 2012; Siskos et al., 2016)) is the existence of an instance of parameters compatible with $\succsim_R$. We call this the *compatibility problem*. When using PROMETHEE II, to find a set of parameters compatible with $\succsim_R$, one should find $\beta \in \mathscr{B}$ such that

$$E^R(\beta, \varepsilon) \coloneqq \begin{cases} \phi(a) \geq \phi(b) \quad \forall (a, b) \in A^2 \text{ with } a \succsim_R b \\ \phi(a) - \phi(b) \geq \varepsilon \quad \forall (a, b) \in A^2 \text{ with } a \succ_R b \\ \phi(a) = \phi(b) \quad \forall (a, b) \in A^2 \text{ with } a \sim_R b \end{cases} \tag{14}$$

$\varepsilon$ is an auxiliary variable introduced to convert strict inequalities to non-strict inequalities. A positive value of $\varepsilon$ implies that strict inequalities are respected whereas a nonpositive value implies that they are not.

**Proposition 5.1.1.** *The compatibility problem for a given performance table when using PROMETHEE II with shape-free PFs is a LOP with $T + 1$ real variables and a number of constraints growing linearly with respect to the number of reference comparisons $\eta_R$.*

*Proof.* If the net flow scores are formulated as in Theorem 3.1.1, $E^R(\beta, \varepsilon)$ describes linear constraints on the variables $\beta$ and $\varepsilon$. The only variables are $\beta \in$ $\mathbb{R}^T$ and $\varepsilon \in \mathbb{R}$, hence $T + 1$ real variables. Let $\mathscr{B}_R(\varepsilon) = \left\{ \beta \in \mathscr{B} : E^R(\beta, \varepsilon) \right\}$ be the feasible preference region. As proposed by Greco et al. (2010), if the LOP

$$\varepsilon^* = \max \varepsilon \tag{15a}$$

$$\text{s.t. } \varepsilon \in \mathbb{R}, \beta \in \mathscr{B}_R(\varepsilon) \tag{15b}$$

admits a solution $\varepsilon^* > 0$, the corresponding values of $\beta_{k,t}$ yield an instance of PROMETHEE parameters compatible with $\succsim_R$. Let us note that if no reference pair on strict preferences is provided, then $\varepsilon$ is unbounded. An adapted feasibility LOP can be formulated without $\varepsilon$ for such situations. $\square$

When using PROMETHEE I, $a \succsim_R b$ would require

$$\begin{cases} \phi^+(a) \geq \phi^+(b) \\ \phi^-(a) \leq \phi^-(b) \end{cases} \tag{16}$$

which are also linear inequalities in $\beta$ according to 3.1.1. All the results presented in the following sections thus only focus on PROMETHEE II but can easily be adapted to PROMETHEE I by adapting $\mathscr{B}_R$ using eq. (16) whenever needed.

Let us suppose that, as required for PROMETHEE-GKS (Kadziński et al., 2012), the DM is able to provide intra-criteria reference information in the form of one or two (disjoint) real intervals $\left[ q_{k,*}, q_k^* \right]$ and $\left[ p_{k,*}, p_k^* \right]$ that indicate valid ranges of indifference and preference thresholds. Such requirements can be imposed by adding linear constraints to problem (15). Indeed:

- $q_k \geq q_{k,*}$ if and only if $\left[ d \leq q_{k,*} \Rightarrow P_k(d) = 0 \right]$ which by monotony is equivalent to $P_k\left(q_{k,*}\right) = 0$ ($P_k$ is constant until $q_{k,*}$), that is,

$$\sum_{t: m_{k,t} \leq q_{k,*}} \beta_{k,t} = 0. \tag{17}$$

- $q_k \leq q_k^*$ if and only if $\left[d > q_k^* \Rightarrow P_k(d) > 0\right]$, i.e.

$$\sum_{t=1}^{\tau_{k,q}} \beta_{k,t} \geq \varepsilon \tag{18}$$

  where $\tau_{k,q}$ is given by $m_{k,\tau_{k,q}} = \min\left\{m_{k,t} \in \mathcal{M}_k : m_{k,t} > q_k^*\right\}$. If $\tau_{k,q}$ does not exist (because all $m \in \mathcal{M}$ verifies $m \leq q_k^*$) then there is no need to add a constraint.

- $p_k \geq p_{k,*}$ if and only if $\left[d < p_{k,*} \Rightarrow P_k(d) < 1\right]$, i.e.

$$\sum_{t:m_{k,t}<p_{k,*}} \beta_{k,t} + \varepsilon \leq \sum_{t=1}^{T_k} \beta_{k,t}. \tag{19}$$

  If $m < p_{k,*}$ for all $m \in \mathcal{M}_k$ then eq. (19) is impossible to satisfy and the DM must revise the provided information.

- $p_k \leq p_k^*$ is equivalent to imposing that $P_k$ reaches its maximum at the first possibility at or after $p_k^*$, i.e.

$$\sum_{t=1}^{\tau_{k,p}} \beta_{k,t} = \sum_{t=1}^{T_k} \beta_{k,t} \tag{20}$$

  where $\tau_{k,p}$ is given by $m_{k,\tau_{k,p}} = \min\left\{m_{k,t} \in \mathcal{M}_k : m_{k,t} \geq p_k^*\right\}$. Analogously to $t_{q,\text{high}}$, if $t_{p,\text{ high}}$ does not exist there is no need to add any new constraint.

The remainder of this section contains multiple results based on LOP (15) that allow DMs to draw conclusions based on $\succsim_R$.

For the sake of conciseness, we consider that for any reference subset one could find at least one compatible instance of parameters. This is a fair assumption if the DM works by iteration, adding more and more reference relations (by progressively adding constraints to $\mathscr{B}_R$) until they are either unable to formulate more, or adding another would make the problem infeasible. For situations where communication with the DM is limited and one should work with a single reference set, solutions have been proposed to deal with inconsistencies, for example by Mousseau et al. (2003).

## *5.2. Reformulating PROMETHEE-GKS*

In this section, we reformulate results proposed in (Kadziński et al., 2012) related to ROR for PROMETHEE II. The conceptual ideas presented in this section are hence directly inspired by existing ones regarding ROR, our main contribution is the removal of structural constraints, required in the original formulation.

### *5.2.1. Necessary and possible relations*

For any pair $(a, b) \in A^2$, we want to study whether $a \succsim^N b$ (*i.e.*, $\phi(a) \geq \phi(b)$ for all instances of $\beta$ compatible with $\succsim_R$). To do so, one can solve the following LOP adapted from (Kadziński et al., 2012) composed of $T + 1$ variables and $\eta_R + 2$ constraints.

$$\max_{\varepsilon, \beta} \varepsilon \text{ s.t.} \tag{21a}$$

$$E^N(a, b) \begin{cases} \varepsilon \leq \phi(b) - \phi(a) \\ \beta \in \mathscr{B}_R(\varepsilon) \end{cases} \tag{21b}$$

If this problem has an optimal solution with $\varepsilon^N(a, b) = \max \varepsilon \leq 0$ then one can conclude that there is no $\beta \in \mathscr{B}_R$ such that $\phi(b)$ is greater than $\phi(a)$, hence $a \succsim^N b$.

In a similar way, to verify if $a \succsim^P b$ (*i.e.* $\exists \beta \in \mathscr{B}$ such that $\phi(a) \geq \phi(b)$) one can solve the following problem :

$$\max_{\varepsilon,\beta} \varepsilon \text{ s.t.} \tag{22a}$$

$$E^P(a,b) \begin{cases} \phi(a) \geq \phi(b) \\ \beta \in \mathscr{B}_R(\varepsilon) \end{cases} \tag{22b}$$

If this problem admits a solution with $\varepsilon^P(a,b) = \max \varepsilon > 0$ then $\exists \beta \in \mathscr{B}$ such that $a \succsim b$ that is compatible with $\succsim_R$.

### 5.2.2. Extreme flow-score analysis

The highest and lowest possible flow scores of each alternative can also be easily computed using LOPs, since $\phi(a)$ is linear in $\beta$, the problems

$$\min_{\beta \in \mathscr{B}_R(\varepsilon)} \phi(a) \text{ and } \max_{\beta \in \mathscr{B}_R(\varepsilon)} \phi(a) \tag{23}$$

are both linear. Since $\varepsilon$ is not in their objective functions however, it should be fixed as an arbitrary small value used to convert strict inequalities into non-strict ones.

### 5.2.3. Extreme rank analysis

As the PROMETHEE II method constructs a ranking of alternatives, instead of focusing on possible or necessary pairwise relations between alternatives, one could be interested in the best and worst ranks a given alternative could reach with $\beta \in \mathscr{B}_R$. We do not present the adapted problems in this paper for the sake of conciseness, but the idea remains the same.

### 5.2.4. Comparison between the two formulations

The main distinctions between the LOPs formulated in this work and the ones from (Kadziński et al., 2012) are observed from the compatibility LOP (15). As mentioned in Proposition 5.1.1, it is composed of $T + 1$ real variables and $O(\eta_R)$ constraints, whereas the PROMETHEE-GKS equivalent problem is always com-posed of $q \cdot C_n^2 + 1$ real variables and $O\left(\eta_R + qn^4\right)$ constraints. Indeed, in the standard approach each $\pi_k(a, b)$ is associated to a different problem variable thus at least $q \cdot C_n^2$ variables are always needed, whereas $T \leq q \cdot C_n^2$. In particular, if many differences between alternatives’ performances are equal, $T \ll q \cdot C_n^2$. Moreover, enforcing monotony of PFs based on $\pi_k(a, b)$ is done in PROMETHEE-GKS by adding a great number of constraints of the form

$$\pi_k(a, b) \leq \pi_k(c, d) \text{ if } d_k(a, b) < d_k(c, d) \tag{24}$$

for all $(a, b, c, d) \in A^4$ and all $k \in K$, and similarly in case of equality, that is of magnitude $O\left(qn^4\right)$. In contrast, using the $\beta$ parameterization naturally enforces monotony of PFs without additional constraints. Additionally, if the DM provides reference information regarding valid ranges of preferences parameters, the $\beta$-formulation requires the addition of only two constraints per range (*e.g.* providing $q_{k,*}, q_k^*$ for some $k \in K$ requires to add constraints (17) and (18)); whereas the PROMETHEE-GKS formulation requires $2C_n^2$ new constraints, two for each $\pi_k(a, b)$).

The cost for this gain in LOP size is that the distinct magnitudes $\mathcal{M}_k$ must be computed before formulating the problem to determine $T$, but these computations can be done only once per performance table and any of the above LOPs can be solved from them. Some simulations based on existing datasets are summarized in section 6. In every situation the introduced cost in preprocessing time is much below the gain in solve time.

## 6. Computational Experiments

Various numerical analyses were performed regarding the scalability of the reparameterization proposed in section 3. First, correctness analyses allowed us to verify that Theorem 3.1.1 indeed leads to the same net flow scores as traditional PROMETHEE approaches. Second, scalability analyses provided empirical validation of the results predicted in preceding sections of this paper regarding the growth of $T$ in different contexts and the computational speedup of the adaptation of ROR compared to PROMETHEE-GKS.

All simulations were performed using the Python 3.14 programming language, the code is available as supplementary material. LOPs were modelled using the PuLP library (Mitchell et al., 2011) and solved using the HiGHS open source solver (Huangfu & Hall, 2018) on a desktop equipped with an 11th Gen Intel Core i9-11900K @ 3.50GHz processor, and 32GB of RAM.

## *6.1. Artificial generation of datasets*

Computations were performed on generated random performance tables and preference parameters. The generation of each table was done by specifying a number of alternatives ($n$) and of criteria ($q$). For each criterion, the structure of its scale was specified between either

- “ordinal-$l$” scales for $l \in \mathbb{N}$, which are composed of integer performances in the $[0, l]$ range;
- or $\mathcal{N}(0, 1)$ scales, which performances take real values distributed according to the standard normal distribution.

These two types of scales were considered because $T$ scales with the number of distinct magnitudes. In many real datasets, performances of some criteria are evaluated from a discrete set of values and multiple alternatives can have the same performance on some criterion. Such situations would be difficult to generate from dense scales such as $\mathcal{N}(0, 1)$, hence the introduction of “ordinal-$l$” scales.

The sampling procedure for the various parameters is provided in supplementary material.

## *6.2. Numerical equivalence*

Across the tested configurations, $n \in \{8, 10, 12, 15, 20, 27, 35\}$ and $q = 4$ criteria, two following $\mathcal{N}(0, 1)$ scales and two following ordinal-10 scales, the maximum componentwise difference between the traditional and $\beta$-based calculations of outranking flow scores was of order $10^{-16}$, corresponding to numerical precision.

## *6.3. Scalability analyses*

Scalability analyses were performed to study how $T$ scales with problem size and to compare the speed of computation of PROMETHEE-GKS and the proposed adaptation of ROR. As explained further above, the main goal of this paper is to illustrate the versatility of the $\beta$ parameterization, by reformulating ROR for PROMETHEE II among other things. For this reason, scalability experiments regarding ROR only focus on extreme flow scores (problem (23)) and not on extreme ranks, nor necessary and possible relations.

### *6.3.1. Number of parameters ($T$)*

To assess scalability of $T$ with respect to the performance table, we considered performance tables composed of $n$ alternatives for $n \in \left\{4 \cdot 2^k : k = 1, \ldots, 6\right\}$ evaluated on $q = 6$ criteria with four different setups: all criteria are sampled on an ordinal-10 scale, all criteria are sampled on an ordinal-20 scale, all criteria are sampled on an $\mathcal{N}(0, 1)$ scale, and two criteria are sampled on each of the above scale (hence six criteria in total). The two first setups are called “sparse” scales and the latter two “dense” scales. For each configuration, $N = 30$ runs were performed. The results are displayed in Figure 2.

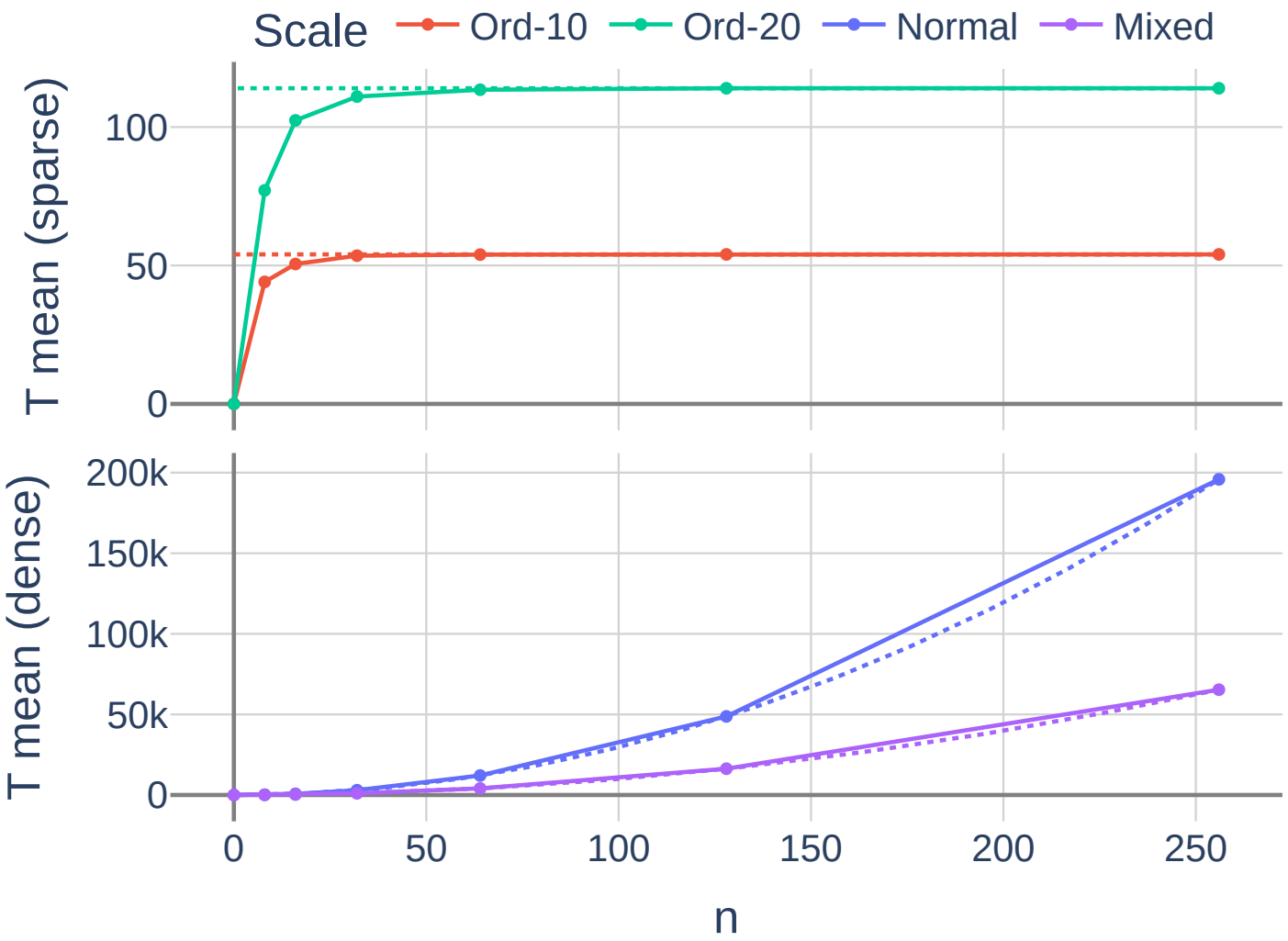

Figure 2: Scalability of $T$ with respect to the number of alternatives $n$ for ordinal-10 and ordinal-20 scales (“sparse”, above), $\mathcal{N}(0, 1)$ and mixed scales (“dense”, below). Dashed lines represent the predicted worst-case values.

When using ordinal-10 scales, the average number of parameters stabilises when $n > 16$ to $\overline{T} = 54$, which is $9 \cdot q$, as expected (9 being the number of possibly observed magnitudes on an ordinal-10 scale). Similarly, it stabilizes to $\overline{T} = 114 = 19 \cdot q$ when using ordinal-20 scales. It scales following exactly $T = q \cdot C_n^2$ when performances are distributed on a $\mathcal{N}(0, 1)$ scale. In the mixed scales scenario, $\overline{T}$ scales as $2C_n^2 + 19 \cdot 2 + 9 \cdot 2$. Each scenario matches prediction.

Let us emphasize that when $n$ is large, even if only two alternatives have the same performance on one criterion $k$, then the worst case for $T_k$ is much below the absolute worst case of $C_n^2$, the exact gain being $C_n^2 - C_{n-1}^2 = n - 1$.

### 6.3.2. Extreme flows scalability

The following configurations were used for the extreme flows experiments:

- $n$ alternatives for values of $n$ increasing until the average total solving time exceeds the arbitrary threshold of 30 seconds;
- $\eta_R = 10$ reference comparisons sampled from $\succsim_R$ generated as explained in section 6.1 from a hidden $\beta$;
- $q = 5$ criteria all sampled either from ordinal-10 scale or all from $\mathcal{N}(0, 1)$ scale (both settings were considered independently).

For each configuration, $N = 30$ runs were performed according to the following steps:

1. the generated performance table is processed to compute the win-loss balance matrix $S$ and the number $T$ of real parameters,
2. the LOP to compute the maximum flow (23) is built using PuLP and solved using HiGHS,
3. the LOP to compute the maximum flow as proposed in PROMETHEE-GKS is built and solved similarly.

The elements measured during each step are $T$, the duration of processing $\tau_{\text{proc}}$, the duration for building the respective LOP $\tau_{\beta,\text{ b}}; \tau_{\text{GKS, b}}$ and for solving $\tau_{\beta,\text{ s}}; \tau_{\text{GKS, s}}$. The total times for each formulation are computed as

$$\tau_\beta = \tau_{\text{proc}} + \tau_{\beta,\text{ b}} + \tau_{\beta,\text{ s}} \tag{25a}$$

$$\tau_{\text{GKS}} = \tau_{\text{GKS, b}} + \tau_{\text{GKS, s}} \tag{25b}$$

since PROMETHEE-GKS does not require any preprocessing. The average results over the N=30 runs are displayed in Figures 3 (ordinal-10 scales) and 4 ($\mathcal{N}(0, 1)$ scales).

One can observe from Figure 3 that, with ordinal-10 scales, computation time stabilizes to $\tau_\beta \approx 0.006s$ when using the $\beta$ formulation, while it keeps scaling up to $\tau_{\text{GKS}} \approx 25s$ with $n = 30$ alternatives when using the PROMETHEE-GKS formulation. As predicted in section 5.2.4, when there are enough alternatives ($n > 10$ here) the number $T$ of observed magnitudes reaches its maximum and the size of the LOP (23) does not increase with $n$ afterwards. In contrast, when considering $\mathcal{N}(0, 1)$ scales, adding more alternatives implies most probably adding newly observed magnitudes, hence increasing $T$ and the size (23). As such, one can observe from Figure 4 that $\tau_{\beta}$ scales with respect to $n$ in a trend similar to $\tau_{\text{GKS}}$, but there is still a global computational speedup, approximately of order 10. This gain can be explained by the absence of constraints to impose PFs structural integrity, as explained in section 5.2.4.

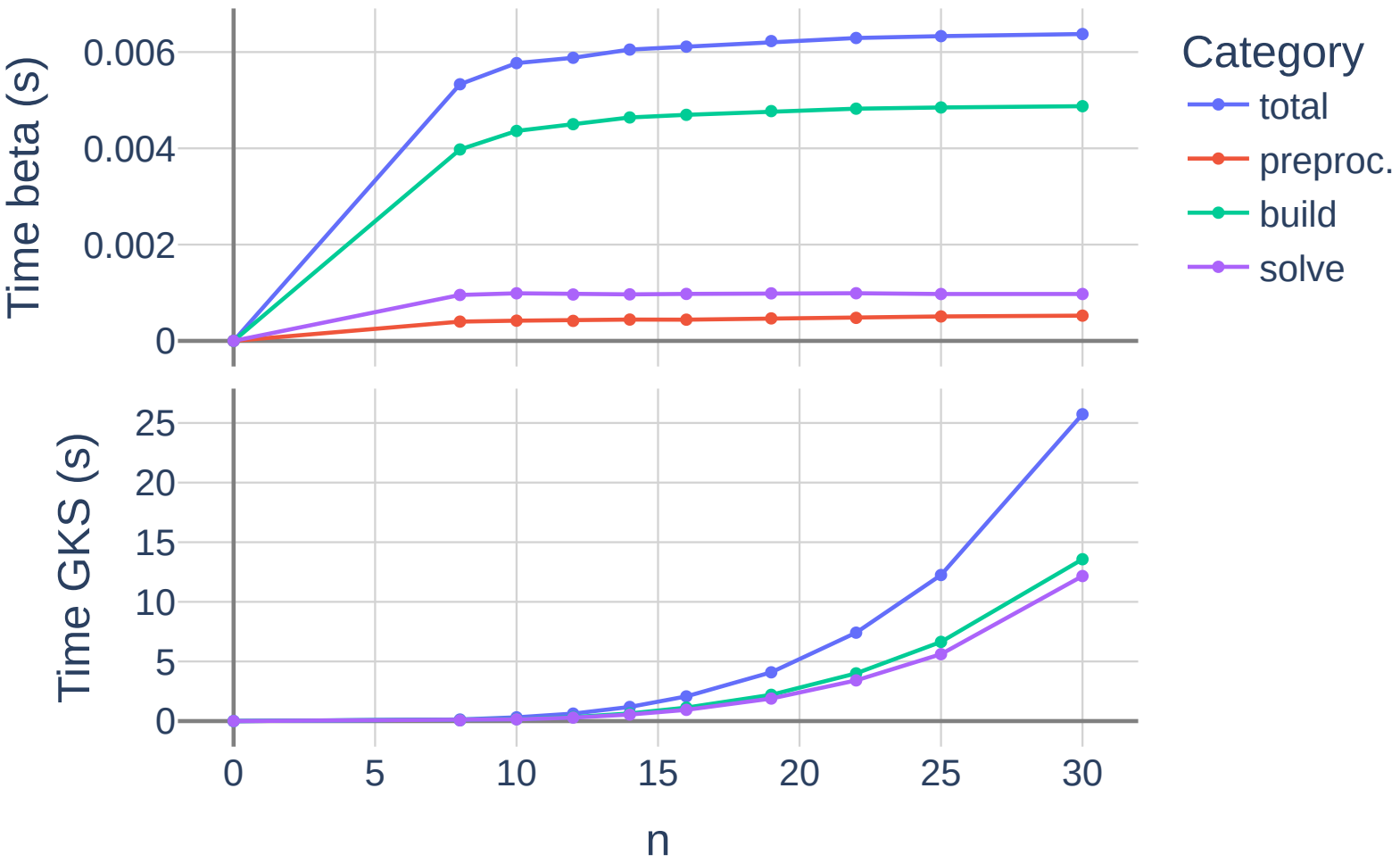

Figure 3: Comparison of the scalability of computation time between the proposed reformulation (above) and PROMETHEE-GKS (below), with $q = 5$ criteria with performances distributed on ordinal-10 scales.

By observing the distribution of the total computation time between preprocessing, problem building, and solving, it is rather clear that the building phase is the most impactful step of the process with the $\beta$ formulation, especially when using $\mathcal{N}(0, 1)$ scales where the preprocessing time and solve time are negligible in comparison. Conversely, build and solve time are of the same order when using PROMETHEE-GKS. There is probably room for technical improvement for building the problems, for example by using more performant tools or writing more efficient code.

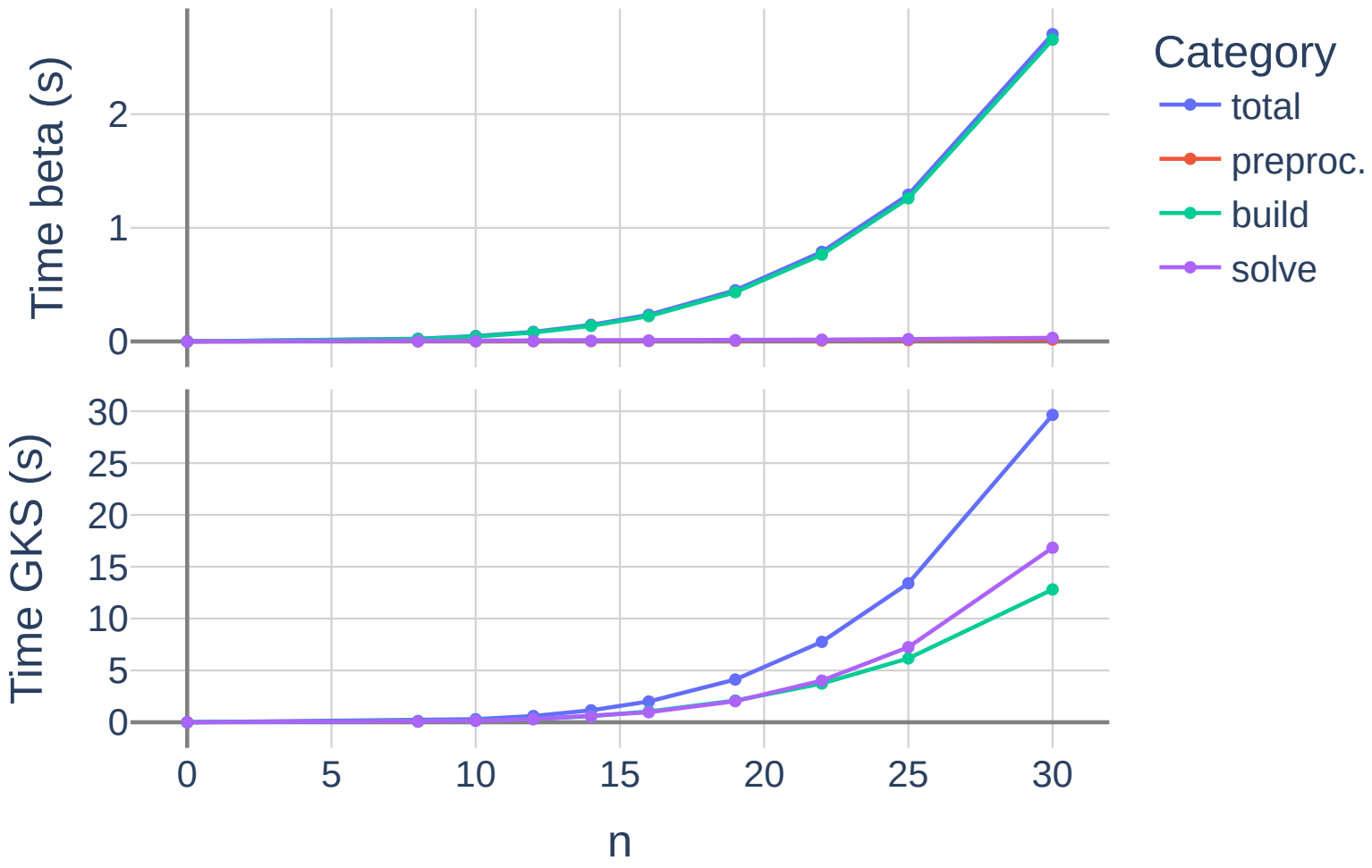

Figure 4: Comparison of the scalability of computation time between the proposed reformulation (above) and PROMETHEE-GKS (below), with $q = 5$ criteria with performances distributed on $\mathcal{N}(0, 1)$ scales.

These results suggest that the proposed formulation is particularly advantageous for ordinal or discrete performance scales, where the number of distinct observed differences quickly saturates. For dense continuous scales, the gain is smaller but remains significant because the formulation avoids the monotonicity constraints required in the PROMETHEE-GKS formulation. In addition, reducing build time (for both formulations) would make the speedup even more important.

## 7. Conclusion

In this paper, we proposed a reformulation of traditional PROMETHEE preference parameters in order to better understand their influence on the final ranking, and clarify how parameters related to different criteria are considered together. In the proposed approach, a nonnegative parameter $\beta$ is defined for every observed difference of performances, over all criteria, each entry of $\beta$ corresponding to a weighted increment of PF between successive differences. The number of parameters is thus inherently tied to the considered performance table.

The main theoretical result is that positive, negative and net flow scores can be expressed linearly in these parameters that sum to one, in contrast to traditional parameters which exhibit monotony constraints. This additive structure gives new interpretations of PROMETHEE's preference parameters and clarifies *how* some parameter values influence the final ranking. This also opens doors regarding both theoretical and practical results. On the theoretical side, it allowed us to characterize the set of achievable flow scores over the whole set of admissible parameters as the convex hull of a set of points deduced from the performance table. We also show that Pareto efficiency of an alternative does not guarantee that it can be ranked first using PROMETHEE. On the practical side, the $\beta$-formulation can be used to facilitate computations of existing methods. We exemplified this by proposing a reformulation of LOPs for ROR and compared them to the existing ones of PROMETHEE-GKS. By comparison, our reformulation requires fewer variables and avoids many explicit structural constraints, leading to substantial speedups.

The main limitation is that the parameterization is tied to the considered performance table. This is not an issue for sensitivity analyses or aggregation-disaggregation procedures, but it is not adapted for evolving sets of alternatives. Moreover, simulations confirmed that the number of parameters can increase quadratically with respect to the number of alternatives, but can also stabilize if the scales of the criteria are finite.

Future work should thus investigate how to generalize the parameterization to changing sets of alternatives. We also consider that the $\beta$-formulation gives a new way of interpreting PROMETHEE methods and offers new perspectives. As discussed earlier, the convex-hull characterization of net flow scores can be developed further to characterize what rankings can be represented using PROMETHEE II or which alternatives can or cannot reach first rank. It can also be used to study sets of parameters leading to the same rankings for a given performance table. Regarding more practical matters, aggregation-disaggregation approaches (other than ROR) can also be reformulated for both speed and clarity improvements; and many sensitivity analyses frameworks could benefit from the $\beta$-formulation of PROMETHEE.

In conclusion, the proposed parameterization illustrates that the performance table plays an active role in shaping the rankings achievable by PROMETHEE methods, and it provides a compact optimization-based framework for analyzing this structure.